\documentclass[11pt,a4paper]{article}
\usepackage{amsfonts,amsgen,amstext,amsbsy,amsopn,amsfonts,amssymb,amscd}
\usepackage[leqno]{amsmath}
\usepackage{amsthm}
\usepackage{epsf,epsfig}
\usepackage{float}
\usepackage{dsfont}
\usepackage{color}
\usepackage{diagbox}
\usepackage{multirow}
\usepackage{mathrsfs}
\usepackage{graphicx}
\usepackage{subfigure}
\usepackage{epstopdf}
\usepackage[hidelinks]{hyperref}
\newif\ifmanuscript
\manuscriptfalse
\newcommand{\reading}[2]{\ifmanuscript#1\else#2\fi}

\newtheorem{theorem}{Theorem}[section]
\newcommand{\F}{\mathcal F}
\newcommand{\G}{\mathcal G}
\newtheorem{lemma}[theorem]{Lemma}
\newtheorem{proposition}[theorem]{Proposition}
\newtheorem{fact}[theorem]{Fact}
\newtheorem{conjecture}[theorem]{Conjecture}
\newtheorem{observation}[theorem]{Observation}
\theoremstyle{definition}
\newtheorem{example}[theorem]{Example}
\newtheorem{definition}[theorem]{Definition}
\numberwithin{equation}{section}

\title{The Minimum Degree of Four-wise Union Families}

\author{Peter Frankl$^1$, Jian Wang$^2$\\[10pt]
$^{1}$R\'{e}nyi Institute, Budapest, Hungary\\[6pt]
$^{2}$School of Mathematics,
Sichuan University,
Chengdu, China\\[6pt]
E-mail: $^1$frankl.peter@renyi.hu, $^2$wangjianmath01@scu.edu.cn
}

\date{}

\begin{document}
\maketitle
\begin{abstract}
Let $n$ be a positive integer and let $\F$ be a family of subsets of an
$n$-element set. We prove that if
no four members of $\F$ cover the ground set, then some vertex belongs
to at most $2^{n-5}$ members of $\F$. This proves one of the two open cases of
Daykin's minimum degree conjecture from 1978. The bound is sharp for every
$n\ge5$.
\end{abstract}

{\noindent\emph{Keywords.} Minimum degree, intersecting families, diversity.\par
\par}

\section{Introduction}

For a finite set $X$ let $2^X$ be its power set.
Subsets $\F\subset 2^X$ are called \emph{families},
\reading{$\F$}{$X$} is the \emph{ground} set.
For $Y\subset X$ let $\F|_Y=\{F\cap Y:F\in\F\}$ be the trace of
$\F$ on $Y$. Note that if $X=Y_1\cup\cdots\cup Y_\ell$ is a partition then
\begin{equation}\label{eq:trace}
  |\F|\le\prod_{1\le i\le\ell}\bigl|\F|_{Y_i}\bigr|.
\end{equation}
Here and below $n=|X|$, and $\subset$ denotes inclusion allowing equality.

For $r\ge2$, $\F\subset 2^X$ is called \emph{$r$-wise union} if
$F_1\cup\cdots\cup F_r\ne X$ for all choices of $F_1,\ldots,F_r\in\F$.
Erd\H{o}s, Ko and Rado~\cite{EKR} noted that a $2$-wise union family
can contain at most one of each complementary pair $(F,F^c)$ where
$F\subset X$, $F^c=X\setminus F$. Hence
\begin{equation}\label{eq:half}
  |\F|\le 2^{|X|-1}\qquad\text{for such families.}
\end{equation}
For an arbitrary $x\in X$, $2^{X\setminus\{x\}}$ shows that
\eqref{eq:half} is best possible for $r\ge3$ as well.

The family $\F\subset 2^X$ is called \emph{covering} if
$\bigcup_{F\in\F}F=X$. Let us recall
\begin{theorem}[Brace and Daykin~\cite{BD}]\label{thm:bd}
Suppose that $\F\subset 2^X$ is $r$-wise union and covering. Then
\begin{equation}\label{eq:bd}
  |\F|\le\frac{r+2}{2^{r+1}}\,2^n.
\end{equation}
\end{theorem}
For $r=2$, \eqref{eq:bd} reduces to
\reading{\eqref{eq:trace}}{\eqref{eq:half}}
but for $r\ge3$ it is much stronger.

\begin{example}[\cite{BD}]\label{ex:bd}
Let $|X|\ge r+1$ and $Z\subset X$, $|Z|=r+1$. Define
\[
  \mathcal B_Z=\{B\subset X:|B\cap Z|\le1\}.
\]
Obviously, $\mathcal B_Z$ is $r$-wise union with
$|\mathcal B_Z|=(r+2)2^{n-r-1}$.
\end{example}

Let us recall the following sharpening of Theorem~\ref{thm:bd}.

\begin{theorem}[\cite{F19}]\label{thm:frankl-refinement}
Let $r\ge 3$ and let $\F\subset 2^X$ be covering and $r$-wise union.

\textup{(i)} If $\F$ is not
contained in $\mathcal B_Z$ for any $(r+1)$-set $Z\subset X$, then
\[
   |\F|\le (r+6)2^{n-r-2}.
\]

\textup{(ii)} If $|F_1\cup F_2\cup F_3|\le n-3$ for all
$F_1,F_2,F_3\in\F$, then
\[
   |\F|\le 7\cdot 2^{n-6}=\tfrac78\,2^{n-3}.
\]
\end{theorem}

For $x\in X$ and $\F\subset 2^X$ define
\reading{$\F(x)=\F|_{X\setminus\{x\}}$}%
{$\F(x)=\{F\setminus\{x\}:x\in F\in\F\}$},
the \emph{link} of $x$.
Define the \emph{minimum degree} $\delta(\F)=\min_{x\in X}|\F(x)|$.
Then $\delta(\F)\reading{>1}{\ge1}$ if and only if $\F$ is covering. Note that $\delta(\mathcal B_Z)=2^{n-r-1}$. Based on this,
in 1978 Daykin~\cite{D} made the following
conjecture.

\begin{conjecture}\label{conj:daykin}
Let $r\ge3$ and $|X|=n\ge r+1$.
Suppose that $\F\subset 2^X$ is
covering and $r$-wise union. Then
\begin{equation}\label{eq:daykin}
   \delta(\F)\le 2^{n-r-1}.
\end{equation}
\end{conjecture}

Daykin and Frankl proved
Conjecture~\ref{conj:daykin} for $r\ge25$~\cite{DF}, and in \cite{F} it was extended
 to $r\ge5$. However the cases $r=3,4$ of Conjecture~\ref{conj:daykin} resisted all efforts.

The aim of the present work is to prove \eqref{eq:daykin} in the case $r=4$.

\begin{theorem}\label{thm:main}
Let $|X|=n\ge1$. If $\F\subset 2^X$ is $4$-wise union, then
\[
   \delta(\F)\le 2^{n-5}.
\]
For every $n\ge5$ the bound is best possible.
\end{theorem}

\section{The elementary part of the proof}\label{sec:observations}

For $r\ge2$, $s\ge1$ let us say that the families
$\F_1,\ldots,\F_r\subset 2^{[n]}$ are \emph{cross $s$-union}
if $|F_1\cup\ldots\cup F_r|\le n-s$ for all choices of
$F_i\in\F_i$, $1\le i\le r$. Recall the following theorem.

\begin{theorem}[\cite{F}]\label{thm:three-cross-product}
Suppose that $\F_1,\F_2,\F_3\subset 2^{[n]}$ are cross $2$-union.
Then
\begin{equation}\label{eq:three-cross-product}
  |\F_1|\,|\F_2|\,|\F_3|\le\bigl(2^{n-2}\bigr)^3
\end{equation}
with equality holding if and only if for some $(n-2)$-set $Z\subset[n]$,
$\F_1=\F_2=\F_3=2^Z$.
\end{theorem}

From now on $\F\subset 2^{[n]}$ is a covering, $4$-wise union family
with $\delta(\F)\ge2^{n-5}$. Since for $G\subset F\in\F$ adding $G$ to
$\F$ does not alter these properties we may assume that $\F$ is a
\emph{downset}, that is, $G\subset F\in\F$ always implies $G\in\F$.
For $r\geq 3$, let us define $t_r(\F)$ as the maximal integer satisfying
$|F_1\cup\cdots\cup F_r|\le n-t_r(\F)$ for all $F_1,\ldots,F_r\in\F$.

\begin{definition}\label{def:hole}
For $H\subset[n]$, $H\ne\varnothing$ we say that $H$ is a
\emph{hole} (with respect to $\F$) if $|F\cap H|\le1$ for all $F\in\F$.
Obviously any $1$-set is a hole and any non-empty subset of a hole is
a hole too.
\end{definition}

Note that in the Brace--Daykin family $\mathcal B_Z$, $Z$ is a hole.

\begin{proposition}\label{prop:three-hole}
Suppose that $H$ is a hole of size $3$. Then
$\delta(\F)\le2^{n-5}$ with equality if and only if $\F=\mathcal B_Z$ for some
$5$-set $Z$.
\end{proposition}

\begin{proof}
By symmetry, let $H=\{1,2,3\}$. Then $\F(i)\subset 2^{[4,n]}$ for $i=1,2,3$.
We claim that $\F(1),\F(2),\F(3)\subset 2^{[4,n]}$ are cross $2$-union.
Indeed, otherwise we can fix $E_i\in\F(i)$ with
$E_1\cup E_2\cup E_3=[4,n]\setminus\{x\}$ for an appropriate
$x\in[4,n]$. As $\F$ is a covering downset $\{x\}\in\F$.
However together with $E_i\cup\{i\}$, $1\le i\le3$ these are four sets
whose union is $[n]$, a contradiction.

Applying Theorem~\ref{thm:three-cross-product}, we infer
$|\F(1)|\,|\F(2)|\,|\F(3)|\le\bigl(2^{n-5}\bigr)^3$.
By $\delta(\F)\ge2^{n-5}$, for an appropriate $2$-set
$P\subset[4,n]$, $\F(1)=\F(2)=\F(3)=2^{[4,n]\setminus P}$.
By symmetry, let $P=\{4,5\}$.

By the $4$-wise union property, $\{4,5\}$ is a hole.
To conclude the proof let us show that $[5]$ is a hole.
Indeed the opposite would mean that $\{i,j\}\in\F$ for some
$i\in[3]$, $j\in\{4,5\}$. However this contradicts
$\F(i)=2^{[6,n]}$.
\end{proof}

\begin{observation}\label{obs:pair-hole}
$t_2(\F)\ge3$ and if $t_2(\F)=3$ then $\F$ has a hole of size $3$.
\end{observation}

\begin{proof}
By the covering property $t_2(\F)>t_3(\F)>t_4(\F)\ge1$,
proving $t_2(\F)\ge3$. Let now $t_2(\F)=3$ and choose $F_1,F_2\in\F$
with $|F_1\cup F_2|=n-3$. Set $H=[n]\setminus F_1\cup F_2$.
By the $4$-wise union property, $H$ cannot be covered by $F_3,F_4\in\F$.
Hence $H$ is a hole.
\end{proof}

In view of Proposition~\ref{prop:three-hole} and Observation~\ref{obs:pair-hole}, we may assume in the sequel that
$t_2(\F)\ge4$.

\begin{proposition}\label{prop:three-union-gap}
Suppose that $t_3(\F)=2$ and $t_2(\F)\geq 4$. Then $\delta(\F)<2^{n-5}$.
\end{proposition}

\begin{proof}
Choose disjoint sets $Y_1,Y_2,Y_3\in\F$ with $|Y_1\cup Y_2\cup Y_3|=n-2$.
Since $\F$ is a downset, we may assume by symmetry that $Y_1,Y_2,Y_3\in\F$ and
$Y_1\cup Y_2\cup Y_3=[3,n]$. By the $4$-wise union property, $[2]$ is a hole,
that is, $\F(i)\subset 2^{[3,n]}$ for $i=1,2$.
We claim that for $1\le j\le3$, $\F(1)|_{Y_j}$ and $\F(2)|_{Y_j}$
are cross $1$-union (or cross-union for short).
By symmetry, we prove only the $j=1$ case. The opposite would mean
that for appropriate $E,F\in\F$, $\{1,2\}\cup Y_1\subset E\cup F$.
However adding $Y_2$ and $Y_3$ contradicts the $4$-wise union property.

We need a well-known simple statement.

\begin{observation}\label{obs:cross-sum}
Suppose that $\varnothing\ne\G,\mathcal H\subset 2^X$ are cross-union.
Then
\begin{equation}\label{eq:cross-sum}
  |\G|+|\mathcal H|\le2^{|X|}.
\end{equation}
Moreover, in the case of equality there exist $G\in\G$ and $H\in\mathcal H$ with
$|G\cup H|=|X|-1$.
\end{observation}

Note that \eqref{eq:cross-sum} implies
\begin{equation}\label{eq:cross-product}
  |\G|\,|\mathcal H|\le \tfrac14\,2^{2|X|}.
\end{equation}

Using \eqref{eq:cross-product} for $\F(1)|_{Y_j}$ and $\F(2)|_{Y_j}$, $1\le j\le3$
and applying \eqref{eq:trace}, we obtain
\[
  |\F(1)|\,|\F(2)|\le
  \prod_{1\le j\le3}\bigl(2^{|Y_j|-1}\bigr)^2
  =\bigl(2^{n-5}\bigr)^2.
\]
Thus $\delta(\F)\le2^{n-5}$.

Suppose that we have equality. Then for $i=1,2$,
\[
  \F(i)=\F(i)|_{Y_1}\otimes\F(i)|_{Y_2}\otimes\F(i)|_{Y_3}.
\]
Using Observation~\ref{obs:cross-sum}, fix $V_j\in\F(1)|_{Y_j}$ and $W_j\in\F(2)|_{Y_j}$
with $|V_j\cup W_j|=|Y_j|-1$, $j=1,2,3$.
Then $\{1\}\cup V_1\cup V_2\cup V_3$ and
$\{2\}\cup W_1\cup W_2\cup W_3\in\F$. However they contradict
$t_2(\F)\ge4$.
\end{proof}

\section{The part of the proof relying on the analysis of Boolean functions}\label{sec:completion}

Throughout this section, assume that the ground set is $[n]=\{1,\ldots,n\}$.

\begin{lemma}\label{lem:size-degree}
Let $\F\subseteq 2^{[n]}$ be a $4$-wise union complex. Then
\[
  \delta(\F)\le \frac{|\F|}{2}
  \left(1-\sqrt{\frac{|\F|}{2^{n-1}}}\right).
\]
\end{lemma}

We are going to prove this lemma using discrete Fourier analysis. This technique was first used for
 extremal set theoretic problems in the celebrated paper of Kahn, Kalai and Linial~\cite{KKL} on the influence
of variables on Boolean functions. Recently, Chang, Liu and Liu~\cite{CLL} used this approach to prove a correlation inequality conjectured by Friedgut, Kahn,
Kalai and Keller~\cite{FKKK}, which implies Chv\'atal's conjecture.
Later, Ellis, Filmus and Friedgut~\cite{EFF} gave a book-proof of Chv\'atal's conjecture.

To prove Lemma~\ref{lem:size-degree}, identify each $A\subseteq [n]$
with its indicator vector in $\{0,1\}^n$.
For real-valued functions $g,h$ on $\{0,1\}^n$, define the \emph{inner product} by
\[
  \langle g,h\rangle=2^{-n}\sum_{A\subseteq [n]}g(A)h(A).
\]
For $S\subseteq [n]$, define the \emph{Walsh characters} $\chi_S(A)=(-1)^{|S\cap A|}$ and
$\widehat g(S)=\langle g,\chi_S\rangle$.

Let us recall two fundamental results.

\begin{theorem}[Fourier inversion and Parseval's identity~\cite{OD}]\label{thm:fourier}
Let $g,h:\{0,1\}^n\to\mathbb R$.

\textup{(i)} The Walsh characters form an orthonormal basis, and for every
$A\subseteq [n]$ the Fourier inversion formula is
\[
  g(A)=\sum_{S\subseteq [n]}\widehat g(S)\chi_S(A).
\]

\textup{(ii)} Parseval's identity and its bilinear form are
\[
  \langle g,g\rangle = \sum_{S\subseteq [n]}\widehat g(S)^2,\quad
  \langle g,h\rangle = \sum_{S\subseteq [n]}\widehat g(S)\widehat h(S)
                      = 2^n\langle\widehat g,\widehat h\rangle .
\]
\end{theorem}

We also need the following fact.

\begin{fact}
Let $f$ be the indicator of a complex $\F\subseteq 2^{[n]}$.
For every $\varnothing\ne S\subseteq[n]$ and every $i\in S$,
$|\widehat f(S)|\le\widehat f(\{i\})$. In particular,
\begin{equation}\label{eq:singleton-maximum}
  \max_{\varnothing\ne S\subseteq[n]}|\widehat f(S)|
  =\max_{i\in[n]}\widehat f(\{i\}).
\end{equation}
\end{fact}

\begin{proof}
Fix $i\in S$ and let $\mathcal C=\{A\subseteq[n]:A\cup\{i\}\in\F\}$.
By downward closure, $\mathcal C\subseteq\F$, and every member of
$\F\setminus\mathcal C$ omits $i$. Let $\mathbf 1_{\mathcal C}$ be the indicator of $\mathcal C$. Note that $\mathbf 1_{\mathcal C}$ is
independent of coordinate $i$, that is, $\mathbf 1_{\mathcal C}(A)=\mathbf 1_{\mathcal C}(A\cup\{i\})$ for any $A\subset [n]\setminus \{i\}$. It follows that $\mathbf 1_{\mathcal C}$ is orthogonal to every $\chi_T$ with
$i\in T$. Thus
\[
  |\widehat f(S)|
  =\bigl|\langle\mathbf 1_{\F\setminus\mathcal C},\chi_S\rangle\bigr|
  \le\langle\mathbf 1_{\F\setminus\mathcal C},1\rangle
  =\langle\mathbf 1_{\F\setminus\mathcal C},\chi_{\{i\}}\rangle
  =\widehat f(\{i\}). \qedhere
\]
\end{proof}

\begin{proof}[Proof of Lemma~\ref{lem:size-degree}]
Let $f$ be the indicator of $\F$ and let $\alpha=2^{-n}|\F|$.
We may assume $\alpha>0$, since the empty case is immediate.
By $\chi_S(A)=\chi_A(S)$, we have $\widehat f=2^{-n}\sum_{A\in\F}\chi_A$.
For $1\le k\le4$ and $A_1,\ldots,A_k\in\F$, their symmetric difference
is contained in $A_1\cup\cdots\cup A_k\ne[n]$. Thus every character
$\chi_{A_1}\cdots\chi_{A_k}=\chi_{A_1\triangle\cdots\triangle A_k}$ in
the expansion of $\widehat f^{\,k}$ is orthogonal to $\chi_{[n]}$. Hence,
\begin{equation}\label{ineq-key}
  0=2^n\langle\widehat f^{\,k},\chi_{[n]}\rangle
   =\sum_{|S|\text{ even}}\widehat f(S)^k
    -\sum_{|S|\text{ odd}}\widehat f(S)^k,\qquad k=2,3,4.
\end{equation}
For $k=2$, Parseval's identity implies
$\sum_{|S|\text{ odd}}\widehat f(S)^2=\langle f,f\rangle/2=\alpha/2$.
For $k=4$, since $\widehat f(\varnothing)=\alpha$, we have
\[
  \alpha^4
  \le \sum_{|S|\text{ even}}\widehat f(S)^4
   = \sum_{|S|\text{ odd}}\widehat f(S)^4
  \le \frac{\alpha}{2}\max_{|S|\text{ odd}}|\widehat f(S)|^2 .
\]
Thus $\max_{|S|\text{ odd}}|\widehat f(S)|\ge \sqrt{2\alpha^3}$.

Since every singleton has odd size, by \eqref{eq:singleton-maximum} we have
\[
  \sqrt{2\alpha^3}
  \le \max_{|S|\text{ odd}}|\widehat f(S)|
  = \max_{i\in[n]}\widehat f(\{i\})
  = 2^{-n}\bigl(|\F|-2\delta(\F)\bigr),
\]
where $\widehat f(\{i\})=2^{-n}(|\F|-2|\F(i)|)$.
Substituting $\alpha=2^{-n}|\F|$ and rearranging, we obtain
\[
  \delta(\F)\le \frac{|\F|}{2}
  \left(1-\sqrt{\frac{|\F|}{2^{n-1}}}\right). \qedhere
\]
\end{proof}

\begin{proof}[Proof of Theorem~\ref{thm:main}]
If $\bigcup\F\ne[n]$, then $\delta(\F)=0$. Otherwise $n\ge5$, since
one member through each vertex suffices to cover $[n]$. Without loss of generality assume that $\F$ is a downset. Section~\ref{sec:observations} settled the case $t_3(\F)=2$.
If $t_3(\F)\ge3$, by Theorem~\ref{thm:frankl-refinement}\,\textup{(ii)} we have
$\alpha=2^{-n}|\F|\le7/64$. Since $x(1-\sqrt{2x})$ is increasing on
$[0,7/64]$, Lemma~\ref{lem:size-degree} yields
\[
   \delta(\F)\le 2^{n-1}\alpha(1-\sqrt{2\alpha})
   \le \frac74\left(1-\sqrt{\frac7{32}}\right)2^{n-5}
   < 0.932\cdot2^{n-5}. \qedhere
\]
\end{proof}

\section{Concluding remarks}

The only remaining case of Conjecture~\ref{conj:daykin} is $r=3$.
Let $\F$ be a covering $3$-wise union family. If $\F\subset\mathcal B_Z$ for some $4$-set $Z$,
then $\delta(\F)\le\delta(\mathcal B_Z)=2^{n-4}$. Otherwise Theorem~\ref{thm:frankl-refinement}\,\textup{(i)}
with $r=3$ implies $|\F|\le(9/32)2^n$.
We may assume that $\F$ is a downset and let $f=\mathbf 1_{\F}$,
$\alpha=2^{-n}|\F|$.
Note that the $k=3$ case of \eqref{ineq-key} uses only
the $3$-wise union property. Isolating the empty-set term and applying
Parseval's identity, we infer that
\[
   \alpha^3\le\sum_{S\ne\varnothing}|\widehat f(S)|^3
   \le \max_{S\ne\varnothing}|\widehat f(S)|\sum_{S\ne\varnothing}\widehat f(S)^2=\max_{S\ne\varnothing}|\widehat f(S)|(\alpha-\alpha^2).
\]
By \eqref{eq:singleton-maximum}, $\max_{S\ne\varnothing}|\widehat f(S)|=\alpha-2\delta(\F)/2^n$. By $\alpha \le \frac{9}{32}$ we infer that
\[
   \frac{\delta(\F)}{2^n}
   \le\frac{\alpha(1-2\alpha)}{2(1-\alpha)}
   \le\frac{63}{736}.
\]
However, there is still a gap with the conjectured $1/16$.

\vspace{10pt}
\noindent\textbf{Acknowledgement.} The second author was supported by National Natural Science Foundation of China Grant no. 12622121.

\end{document}